\documentclass[12pt]{article}

\usepackage{amsmath,amssymb,amsthm}
\usepackage{mathrsfs}
\usepackage{geometry}
\usepackage{setspace}
\usepackage{graphicx}
\usepackage{cite}

\newtheorem{theorem}{Theorem}
\newtheorem{lemma}{Lemma}

\title{Title}
\author {Hunduma Legesse Geleta\footnotetext{Corresponding author: hunduma.legesse@aau.edu.et}}

\begin{document}
\title{\textbf{Localization, Phase-Locking, and Topological Stability of Harmonic Trinomial Zeros}}

\author{Hunduma Legesse Geleta$^1$\\
\textbf{$^1$}Addis Ababa University College of Natural and Computational Sciences\\
Department of Mathematics, Addis Ababa, Addis Ababa, Ethiopia\\
Email: hunduma.legesse@aau.edu.et
}

\date{}

\maketitle
\begin{abstract}

This paper studies the nonzero zeros of a family of complex harmonic trinomials. Using modulus inequalities, we establish explicit inner and outer radii that confine every nonzero zero to a computable annular region. The equality cases in the radial estimates yield sharp phase-locking constraints for the angular variables. We further analyze two coefficient-scaling regimes and describe the resulting asymptotic configurations, including the distinct outer-scale behavior that arises in a singular limiting regime. A boundary-preserving harmonic homotopy and homotopy invariance of the Brouwer degree then provide a signed topological index relation for the nonzero zeros. These results give a unified framework combining radial localization, angular phase-locking, asymptotic geometry, and signed topological information in the study of harmonic trinomial zeros.

\end{abstract}
\maketitle

	\textbf{Keywords/phrases}: {Annular localization; Deformations; Phase-locking;        
	                            Trinomials; Homotopy;  Topological index.}\\
	                            
\textbf{$^1$Corresponding author: hunduma.legesse@aau.edu.et}	

\section{Introduction}

The study of zeros of complex polynomials is a classical topic in complex analysis. For an analytic polynomial of degree \(n\), the Fundamental Theorem of Algebra guarantees exactly \(n\) zeros in the complex plane, counted with multiplicity. Beyond this existence result, substantial attention has been devoted to locating zeros, estimating their moduli, and understanding their dependence on the coefficients and degrees. Classical results of Marden \cite{Marden}, together with subsequent developments \cite{Dehmer,Melman}, provide fundamental tools for the localization of polynomial zeros.\\

The situation is substantially different for complex-valued harmonic polynomials. A complex-valued harmonic function in a domain \(D\subset\mathbb C\) admits the canonical representation $f(z)=h(z)+\overline{g(z)},$ where \(h\) and \(g\) are analytic in \(D\) \cite{Duren2004}. When \(h\) and \(g\) are polynomials, \(f\) is called a harmonic polynomial. The presence of the conjugate-analytic component changes both the geometry of the zero set and the relationship between degree and zero count. In particular, the number of zeros is not determined solely by the analytic degree. Wilmshurst \cite{Wilmshurst1998} established that a harmonic polynomial of degree \(n\) can have substantially more zeros than an analytic polynomial of the same degree, while further results for important subclasses were obtained by Khavinson and Swiatek \cite{Khavinson2003}. These developments illustrate the need for methods that account simultaneously for the analytic and conjugate-analytic components.\\

Harmonic trinomials provide a natural setting in which these interactions can be studied explicitly. Their relatively simple algebraic form permits precise radial estimates while retaining the essential features of harmonic zero geometry. In particular, the analytic and conjugate-analytic terms may have different radial growth rates and different angular phases. Consequently, both the modulus and the argument of a zero are constrained by the interaction of the three terms.\\

In our previous work \cite{GeletaArarso2022}, we studied analytic trinomials and their harmonic counterparts, with particular emphasis on the family $f(z)=z^n+c\,\overline z^{\,k}-1,~1\leq k\leq n-1,\quad c\in\mathbb R^+.$ For this family, we obtained annular inclusion regions for the zeros and identified the dependence of the radial bounds on the coefficients and degrees. These results provide a starting point for the present investigation, where the lower-order analytic term is itself nonconstant and the conjugate-analytic term has an independent degree.\\

We consider the harmonic trinomial
\begin{equation}\label{trinomial_intro}
f(z)=z^n+a z^k+b\overline z^{,m},
\qquad
n>m>k>0,
\qquad
a,b\in\mathbb C\setminus{0}.
\end{equation}
Writing \(z=re^{i\theta}\), the three terms have radial magnitudes $r^n,~|a|r^k,~|b|r^m,$ respectively. Thus the zero equation involves three distinct radial scales together with the coefficient phases $a=|a|e^{i\alpha},~b=|b|e^{i\beta}.$ The degree ordering \(n>m>k\) is particularly useful because it determines the relative growth of the three terms and leads to two natural radial comparison functions.\\

The resulting localization problem differs from harmonic trinomial families in which one term is constant. For example, Gerardo Barrera, Waldemar Barrera, and Juan Pablo Navarrete \cite{GWJ} considered families of the form $f(z)=a\zeta^n+b\overline{\zeta}^{\,m}+c.$ There the constant term has radius-independent magnitude, whereas in \eqref{trinomial_intro} the term \(az^k\) varies with \(r\). The latter therefore participates directly in both the inner and outer radial balances. This distinction leads to a localization problem governed by the interaction of the three growth rates \(r^n\), \(|a|r^k\), and \(|b|r^m\). Two comparison equations determine positive radii \(r_2\) and \(r_1\). They provide inner and outer barriers for the nonzero zeros. More precisely, the radial comparison shows that every nonzero zero of \eqref{trinomial_intro} lies in the annulus $\mathcal A(r_2,r_1)=\{z\in\mathbb C:r_2<|z|<r_1\}.$ Thus the zero set is confined to a region determined explicitly by the coefficients and the degree hierarchy.\\

The radial estimates also have an angular counterpart. When equality occurs in the triangle inequalities underlying the radial comparisons, the relevant complex terms must have compatible arguments. Writing \(z=re^{i\theta}\), these compatibility conditions lead to congruences involving \(\theta\), \(\alpha\), \(\beta\), and the degrees \(n,m,k\). We refer to these relations as \emph{phase-locking conditions}. They identify the angular configurations associated with equality in the radial balances and provide a natural connection between radial localization and angular geometry.\\

A second component of the analysis is topological. We connect \eqref{trinomial_intro} to the analytic polynomial $P(z)=z^n+a z^k$ through the harmonic homotopy $H_t(z)=z^n+a z^k+t b\overline z^{\,m},~ 0\leq t\leq1.$ On an appropriately chosen annular domain, the radial inequalities ensure that the homotopy remains nonzero on the boundary. Homotopy invariance of the Brouwer degree \cite{Deimling1985,DincaMawhin2021} then gives a signed topological relation for the zeros. In particular, $\sum \operatorname{ind}(f,z)=n-k,$ where the sum is taken over the nonzero zeros in the localized annulus and \(\operatorname{ind}(f,z)\) denotes the local topological index. This is a signed index relation rather than, in general, a statement that the number of nonzero zeros equals \(n-k\). The distinction is essential because harmonic zeros may have positive or negative local index.\\

The asymptotic behavior provides a further perspective on this topological description. When \(|b|\to0\) with \(a\) fixed, the nonzero zeros on a nonzero radial scale approach the roots of $z^{n-k}=-a,$ yielding an \((n-k)\)-point regular angular configuration. In contrast, when \(|a|\to0\) with \(b\) fixed, the outer-scale equation approaches $z^n+b\overline z^{\,m}=0,$ whose nonzero solutions form an \((n+m)\)-point regular angular configuration on the circle $|z|=|b|^{1/(n-m)}.$ The latter is a singular limit: the inner localization radius satisfies \(r_2\to0\). Hence the outer \((n+m)\)-point configuration should be understood as an outer-scale asymptotic description and not as a replacement for the signed degree relation valid for each fixed \(a\ne0\). This distinction clarifies the different roles of asymptotic phase-locking and topological degree in the zero distribution.\\

The main objective of this paper is therefore to develop a unified radial, angular, and topological description of the nonzero zeros of the harmonic trinomial \eqref{trinomial_intro}. We first establish the existence and uniqueness of the positive roots defining the localization radii and use them to obtain an explicit annular region containing all nonzero zeros. We then derive the corresponding angular phase-locking conditions and analyze two parameter regimes in which the zero configuration approaches simpler limiting equations. Finally, we use a boundary-preserving harmonic homotopy to obtain a signed topological index relation. Together, these results extend the localization framework of \cite{GeletaArarso2022} and reveal the additional radial and angular structure arising from the degree hierarchy \(n>m>k>0\).

The paper is organized into four sections. Section~2 presents the necessary preliminaries, including the radial comparison functions and the degree-theoretic facts used in the analysis. Section~3 contains the main results: annular localization, angular phase-locking, the signed topological index relation, and the asymptotic analysis of the relevant parameter regimes. Section~4 summarizes the main conclusions and indicates directions for further investigation.

\section{Preliminaries}

In this section, we collect the basic definitions, notation, and standard results needed for the analysis of zeros of complex-valued harmonic trinomials.\\

A complex-valued function $f=u+iv$ defined on a domain $D\subset\mathbb{C}$ is called harmonic if its real and imaginary parts are harmonic, that is, $\Delta u=u_{xx}+u_{yy}=0,\Delta v=v_{xx}+v_{yy}=0,$ for all $z=x+iy\in D$. If $D$ is simply connected, then $f$ admits a canonical decomposition
\begin{equation}\label{canonical_decomp}
f(z)=h(z)+\overline{g(z)},
\end{equation}
where $h$ and $g$ are analytic in $D$ \cite{Duren2004}. The decomposition is unique after fixing a normalization for one of the analytic components, for example $g(z_0)=0$ at a prescribed point $z_0\in D$. The functions $h$ and $g$ are referred to as the analytic and co-analytic parts of $f$, respectively. When both $h$ and $g$ are polynomials, $f$ is called a harmonic polynomial. Its degree is defined by
\begin{equation}\label{harmonic_degree}
\deg(f)=\max{\deg(h),\deg(g)}.
\end{equation}

Harmonic polynomials generalize analytic polynomials and may exhibit substantially more complicated zero configurations. Unlike analytic polynomials, for which the number of zeros is fixed by the degree when multiplicities are counted, the interaction between the analytic and co-analytic parts can produce a much richer global zero structure. Wilmshurst \cite{Wilmshurst1998} showed that a harmonic polynomial $f$ of degree $n$, with $\deg(h)=n>\deg(g)$, can have at most $n^2$ zeros. Related results for important subclasses and questions concerning extremal configurations were subsequently studied by Khavinson and Swiatek \cite{Khavinson2003}.\\

A basic tool in the localization arguments is the reverse triangle inequality. For arbitrary $w_1,w_2\in\mathbb{C}$,
\begin{equation}\label{standard_triangle}
|w_1+w_2|
\geq
\big||w_1|-|w_2|\big|.
\end{equation}
Equality holds precisely when $w_1$ and $w_2$ are collinear and point in opposite directions, with the evident interpretation when one of them is zero. This equality condition will be used later to identify the angular restrictions associated with zeros attaining the boundary of the localization region. For $0\leq R_1<R_2$, we denote by
\begin{equation}\label{annulus_def}
\mathcal{A}(R_1,R_2)
{z\in\mathbb{C}:R_1<|z|<R_2}
\end{equation}
the open annulus centered at the origin with inner radius $R_1$ and outer radius $R_2$. Its closure is denoted by $\overline{\mathcal{A}}(R_1,R_2)$. This notation will be used throughout the paper for the radial localization regions obtained from the comparison functions.\\

We finally recall the degree-theoretic results used to establish the topological count of zeros. Let $\Omega\subset\mathbb{R}^2$ be a bounded open set and let
$F:\overline{\Omega}\times[0,1]\to\mathbb{R}^2$ be continuous. The following standard homotopy invariance principle will be used.

\begin{theorem}[Homotopy invariance of the Brouwer degree \cite{Deimling1985,DincaMawhin2021}]
Let $\Omega\subset\mathbb{R}^2$ be a bounded open set and let
$F:\overline{\Omega}\times[0,1]\to\mathbb{R}^2$ be continuous. Suppose that $0\notin F(\partial\Omega,t) ~\text{for every }t\in[0,1].$ Then the Brouwer degree $\deg(F(\cdot,t),\Omega,0)$ is independent of $t$. In particular, $\deg(F(\cdot,0),\Omega,0)=\deg(F(\cdot,1),\Omega,0).$

\end{theorem}

The degree can also be expressed as the sum of the local indices of isolated zeros.

\begin{theorem}[Degree as the sum of local indices \cite{DincaMawhin2021}]
Let $\Omega\subset\mathbb{R}^2$ be a bounded open set and let
$F:\overline{\Omega}\to\mathbb{R}^2$ be continuous. Suppose that $0\notin F(\partial\Omega)$ and that all zeros of $F$ in $\Omega$ are isolated. Then

$$
\deg(F,\Omega,0)
=
\sum_{z\in F^{-1}(0)\cap\Omega}
\operatorname{ind}(F,z),
$$

where $\operatorname{ind}(F,z)$ denotes the local topological index of $F$ at the isolated zero $z$. If, in addition, $F$ is $C^1$ in a neighbourhood of each zero and
$J_F(z)\neq0$, then $\operatorname{ind}(F,z)=\operatorname{sgn}J_F(z).$
\end{theorem}

These results provide the degree-theoretic framework required later to relate the localized zeros of the harmonic trinomial to their local topological indices. Together with the modulus inequality and the annular notation introduced above, they form the basic tools used in the proofs of the localization, boundary phase-locking, limiting, and topological results in Section~3.

\section{Main Results}

In this section, we establish a rigorous geometric and topological framework for the zero sets of the harmonic trinomial family $f(z) = z^n + a z^k + b\,\overline{z}^{\,m}$. By checking boundary-contact constraints, relative parameter scaling limits, and homotopy deformations, we derive annular localization regions, discrete phase-locking rays, and an invariant topological root count protected by asymptotic Jacobian stability. We begin by establishing the existence and uniqueness of the reference radii that govern the structural boundaries of our containment domain. 
\begin{lemma}[Existence and Uniqueness of Reference Radii]
\label{lem:unique-positive-roots-corrected}
Let $n > m > k > 0$ and $a, b \in \mathbb{C}\setminus\{0\}$. Define the comparison polynomials $F_1(x), F_2(x)$ and their reduced trinomial forms $G_1(x), G_2(x)$ via the factoring relation $F_i(x) = x^k G_i(x)$ as follows:
\begin{align*}
F_1(x) &= x^n - |b|x^m - |a|x^k, \qquad G_1(x) = x^{n-k} - |b|x^{m-k} - |a|, \\
F_2(x) &= x^n + |b|x^m - |a|x^k, \qquad G_2(x) = x^{n-k} + |b|x^{m-k} - |a|.
\end{align*}
Then each function possesses exactly one strictly positive real zero on $(0, \infty)$, denoted by $r_1 > 0$ for $F_1(x)$ (and $G_1(x)$) and $r_2 > 0$ for $F_2(x)$ (and $G_2(x)$). Moreover the bounding radii satisfy the strict ordering relationship: $0 < r_2 < r_1.$

\end{lemma}
\begin{proof}
The existence and uniqueness of these unique positive real roots follow immediately from factoring out the non-vanishing power $x^k > 0$ over the open positive domain and applying Descartes' Rule of Signs to the descending coefficient sequences of $G_1(x)$ and $G_2(x)$.  For the strict ordering relationship:$0 < r_2 < r_1,$ consider the reduced polynomials $G_1(x)$ and $G_2(x)$ on the open interval $(0, \infty)$. For any $x > 0$, because $b \neq 0$ and $m > k$, the term $|b|x^{m-k}$ is strictly positive. Comparing the two expressions directly yields:
\[
G_1(x) = x^{n-k} - |b|x^{m-k} - |a| < x^{n-k} + |b|x^{m-k} - |a| = G_2(x).
\]
Evaluating this strict inequality at the unique positive root $x = r_2$ where $G_2(r_2) = 0$ gives: $G_1(r_2) < G_2(r_2) = 0.$ Since $G_1(x)$ is strictly negative on $(0, r_1)$ and vanishes exclusively at $r_1$. Because $G_1(r_2) < 0$, it follows immediately that $r_2$ must lie strictly to the left of $r_1$, establishing the strict ordering $0 < r_2 < r_1$.
\end{proof}
\begin{theorem}[Closed Annular Localization]
\label{thm:inclusion}
Suppose $f(z)=z^n+a z^k+b\,\overline{z}^{\,m}, ~ n>m>k>0,$ with $a,b\in\mathbb{C}\setminus{0}$. Let $r_1>0$ and $r_2>0$ be the unique positive roots of $G_1$ and $G_2$, respectively, as defined in Lemma~\ref{lem:unique-positive-roots-corrected}. Then every nonzero zero $z$ of $f$ lies in the closed annulus

$$
\mathcal{A}(r_2,r_1)
=
\{z\in\mathbb{C}:r_2\le |z|\le r_1\}.
$$

\end{theorem}

\begin{proof}
Let $z\neq0$ be a zero of $f$ and set $r=|z|>0.$ Since $f(z)=0$, we have $z^n+a z^k=-b\,\overline{z}^{\,m}.$ Taking absolute values gives $|z^n+a z^k|=|b|\,r^m.$ On the other hand, the reverse triangle inequality yields $|z^n+a z^k|\geq \bigl||z|^n-|a z^k|\bigr|=\bigl|r^n-|a|r^k\bigr|.$ Consequently, $\bigl|r^n-|a|r^k\bigr|\leq |b|r^m.$ Equivalently, $-|b|r^m
\leq r^n-|a|r^k\leq |b|r^m.$ We consider the two resulting inequalities separately.\\

First, from $r^n-|a|r^k\leq |b|r^m$ we obtain $r^n-|b|r^m-|a|r^k\leq0.$ Since $r>0$, division by $r^k$ gives $r^{n-k}-|b|r^{m-k}-|a|\leq0.$ Thus, $G_1(r)\leq0.$ By Lemma~\ref{lem:unique-positive-roots-corrected}, $G_1$ has a unique positive root $r_1$, with
$G_1(x)<0\quad\text{for }0<x<r_1, ~G_1(x)>0\quad\text{for }x>r_1.$ Hence $r\leq r_1.$\\

Second, from $-|b|r^m\leq r^n-|a|r^k$ we obtain $r^n+|b|r^m-|a|r^k\geq0.$ Again, since $r>0$, division by $r^k$ gives $r^{n-k}+|b|r^{m-k}-|a|\geq0.$ Therefore, $G_2(r)\geq0.$ By Lemma~\ref{lem:unique-positive-roots-corrected}, $G_2$ is strictly increasing on $(0,\infty)$ and has the unique positive root $r_2$. Hence $r\geq r_2.$ Combining the two bounds gives
$r_2\leq r\leq r_1.$ Since $r=|z|$, it follows that $r_2\leq |z|\leq r_1.$ Thus every nonzero zero of $f$ belongs to the closed annulus $\mathcal{A}(r_2,r_1)=\{z\in\mathbb{C}:r_2\leq |z|\leq r_1\}.$ This completes the proof.
\end{proof}
\begin{theorem}[Boundary Phase-Locking]
\label{thm:phase-locking}
Suppose $ f(z)=z^n+a z^k+b\,\overline{z}^{\,m},~ n>m>k>0,$ with $a,b\in\mathbb{C}\setminus\{0\}$. Write $a=|a|e^{i\alpha},~b=|b|e^{i\beta},$ where $\alpha=\arg(a)$ and $\beta=\arg(b)$, and let $r_1$ and $r_2$ be the radii defined in Lemma~\ref{lem:unique-positive-roots-corrected}. Then a nonzero zero $z=re^{i\theta}$ of $f$ can lie on the boundary of the annulus $\mathcal{A}(r_2,r_1)=\{z\in\mathbb{C}:r_2\leq |z|\leq r_1\}$ only under the following phase-locking conditions:
\begin{enumerate}
\item[(i)] If $|z|=r_1$, then $(n-k)\theta\equiv\pi+\alpha\pmod{2\pi},~~(n+m)\theta\equiv\pi+\beta\pmod{2\pi}.$
\item[(ii)] If $|z|=r_2$, then $(n-k)\theta\equiv\pi+\alpha\pmod{2\pi},~~(m+k)\theta\equiv\pi+\beta-\alpha\pmod{2\pi}.$
\end{enumerate}
Conversely, for $r=r_1$ or $r=r_2$, respectively, these phase conditions together with the corresponding defining equation for the radius imply $f(re^{i\theta})=0.$
\end{theorem}
\begin{proof}
Suppose $z=re^{i\theta}\neq0$ be a zero of $f$. Since $a=|a|e^{i\alpha},~b=|b|e^{i\beta},$ the equation $f(z)=0$ becomes $r^n e^{in\theta}+|a|r^k e^{i(k\theta+\alpha)}+|b|r^m e^{i(\beta-m\theta)}=0.$ We consider the two boundary circles separately.

\medskip
\noindent\textbf{(i) Outer boundary: $r=r_1$.}

By the definition of $r_1$, $r_1^n=|a|r_1^k+|b|r_1^m.$ Since $z$ is a zero, $z^n=-az^k-b\overline{z}^{\,m},$ and hence $r_1^n=|az^k+b\overline{z}^{\,m}|\leq|a|r_1^k+|b|r_1^m=r_1^n.$ Therefore equality holds in the triangle inequality. Consequently, $az^k~\text{and} ~b\overline{z}^{\,m}$ have the same argument, and their common direction is opposite to that of $z^n$. Thus $n\theta\equiv k\theta+\alpha+\pi\pmod{2\pi},$ and $n\theta\equiv\beta-\theta+\pi\pmod{2\pi}.$ Therefore, $(n-k)\theta\equiv\pi+\alpha\pmod{2\pi},$ ~~ and $(n+m)\theta\equiv\pi+\beta\pmod{2\pi}.$ Conversely, suppose that $r=r_1$ and the two congruences in (i) hold. Then $az^k$ and  $b\overline{z}^{\,m}$ have the same direction, while $z^n$ has the opposite direction. Since $r_1^n=|a|r_1^k+|b|r_1^m,$ it follows that $z^n+az^k+b\overline{z}^{\,m}=0.$ Hence $z$ is a zero of $f$.

\medskip
\noindent\textbf{(ii) Inner boundary: $r=r_2$.}

By the definition of $r_2,~ |a|r_2^k=r_2^n+|b|r_2^m.$ Since $z$ is a zero, $az^k=-z^n-b\overline{z}^{\,m},$ and therefore $|a|r_2^k=|z^n+b\overline{z}^{\,m}|\leq r_2^n+|b|r_2^m=
|a|r_2^k.$ Thus equality holds in the triangle inequality. Hence $z^n$ and  $b\overline{z}^{\,m}$ have the same direction, while their common direction is opposite to that of $az^k$. Consequently, $k\theta+\alpha\equiv n\theta+\pi\pmod{2\pi},$ and $k\theta+\alpha\equiv\beta-m\theta+\pi\pmod{2\pi}.$ The first congruence gives $(n-k)\theta\equiv\pi+\alpha\pmod{2\pi},$ while the second gives $(m+k)\theta\equiv\pi+\beta-\alpha\pmod{2\pi}.$ Conversely, suppose that $r=r_2$ and the two congruences in (ii) hold. Then $z^n$ and  $b\overline{z}^{\,m}$ have the same direction, while $az^k$ has the opposite direction. Since $|a|r_2^k=r_2^n+|b|r_2^m,$ we obtain $z^n+az^k+b\overline{z}^{\,m}=0.$ Thus $z$ is a zero of $f$. Therefore, the possible zeros on the two boundary circles are characterized by the stated phase-locking conditions.
\end{proof}

\begin{theorem}[Asymptotic Angular Phase-Locking under Relative Parameter Scaling]
Suppose $f(z)=z^n+a z^k+b\overline{z}^{\,m},~ n>m>k>0,$ where \(a,b\in\mathbb C\setminus\{0\}\), and write $a=|a|e^{i\alpha}, ~b=|b|e^{i\beta}.$ Then the following asymptotic phase-locking statements hold.
\begin{enumerate}
\item[\rm (i)] \textbf{Co-analytic coefficient vanishing.}
Suppose that \(a\) is fixed and \(|b|\to0\). Then every family of nonzero zeros remaining on a radial scale bounded away from the origin converges to a nonzero zero of the limiting analytic equation $z^n+a z^k=0.$ Consequently, $|z|\longrightarrow |a|^{1/(n-k)}$ and the limiting angular positions are

$$
\theta_j\longrightarrow
\frac{\alpha+(2j+1)\pi}{n-k},
\qquad
j=0,1,\ldots,n-k-1.
$$
Thus the limiting nonzero configuration consists of the \(n-k\) equally spaced roots of
\(z^{n-k}=-a\).

\item[\rm (ii)] \textbf{Analytic perturbation vanishing.}
Suppose that \(b\) is fixed and \(|a|\to0\). Then, on the outer radial scale, the zero equation converges to $z^n+b\overline{z}^{\,m}=0.$ Accordingly, the outer-scale limiting zeros satisfy $|z|\longrightarrow |b|^{1/(n-m)}$ and their angular positions satisfy

$$\theta_j\longrightarrow \frac{\beta+(2j+1)\pi}{n+m},~j=0,1,\ldots,n+m-1.$$

Thus the outer limiting configuration is the regular \((n+m)\)-gon determined by
\(z^n+b\overline{z}^{\,m}=0\). In this second regime the limit is singular: the inner radius
\(r_2\), defined by $r_2^{\,n-k}+|b|r_2^{\,m-k}=|a|,$ satisfies \(r_2\to0\) as \(|a|\to0\). Hence the above outer-scale phase-locking statement does not constitute a global count of the zeros of \(f\) in the singular limit \(a=0\).
\end{enumerate}
\end{theorem}

\begin{proof}
Let $z=re^{i\theta}\ne0 $ be a zero of \(f\).
\medskip
\noindent
\textbf{Case 1: \(|b|\to0\) with \(a\) fixed.}
Dividing the equation \(f(z)=0\) by \(a z^k\), we obtain $\frac{z^{n-k}}{a}+1+\frac{b\overline{z}^{\,m}}{a z^k}=0.$ In polar form, $\frac{r^{n-k}}{|a|}e^{i((n-k)\theta-\alpha)}
+1+\frac{|b|}{|a|}r^{m-k}e^{i(\beta-\alpha-(m+k)\theta)}=0.$ Consider zeros whose radii remain in a compact subset of \((0,\infty)\). Since \(m-k>0\), the last term tends uniformly to zero on such a set as \(|b|\to0\). Hence the limiting equation is $\frac{z^{n-k}}{a}+1=0,$ or $z^{n-k}=-a.$ Taking moduli gives $r^{n-k}=|a|,$ and hence $r\longrightarrow |a|^{1/(n-k)}.$ Taking arguments gives $(n-k)\theta-\alpha\equiv\pi\pmod{2\pi}.$ Therefore

$$\theta_j\longrightarrow\frac{\alpha+(2j+1)\pi}{n-k},~j=0,1,\ldots,n-k-1.$$
These are precisely the \(n-k\) equally spaced nonzero roots of \(z^{n-k}=-a\).

\medskip
\noindent
\textbf{Case 2: \(|a|\to0\) with \(b\) fixed.}

For zeros on the outer radial scale, divide \(f(z)=0\) by
\(b\overline{z}^{\,m}\). We obtain $\frac{z^n}{b\overline{z}^{\,m}}+\frac{a z^k}{b\overline{z}^{\,m}}+1=0.$ Since $\frac{z^n}{\overline{z}^{\,m}}=r^{n-m}e^{i(n+m)\theta},$ this becomes $\frac{r^{n-m}}{|b|}e^{i((n+m)\theta-\beta)}+\frac{|a|}{|b|}r^{k-m}
e^{i((k+m)\theta+\alpha-\beta)}+1=0.$ On the outer scale, \(r\) remains bounded away from zero. In particular, near the limiting radius $r_*:=|b|^{1/(n-m)}>0,$ the factor \(r^{k-m}\) is bounded. Consequently, $\frac{|a|}{|b|}r^{k-m}\longrightarrow0$ as $|a|\to0.$ The limiting equation is therefore $\frac{r^{n-m}}{|b|}e^{i((n+m)\theta-\beta)}+1=0.$ Its modulus equation gives $r^{n-m}=|b|,$ and hence $r\longrightarrow |b|^{1/(n-m)}.$ Its angular equation is $(n+m)\theta-\beta\equiv\pi\pmod{2\pi},$ so that
$$\theta_j\longrightarrow\frac{\beta+(2j+1)\pi}{n+m},~j=0,1,\ldots,n+m-1.$$
Thus the outer limiting configuration is the regular \((n+m)\)-gon associated with the limiting equation $z^n+b\overline{z}^{\,m}=0.$\\

Finally, the localization relation $r_2^{\,n-k}+|b|r_2^{\,m-k}=|a|$ shows that $r_2\longrightarrow0$ as $|a|\to0.$ Hence the annular region used for the nondegenerate problem collapses at the origin in this singular limit. The outer \((n+m)\)-gon therefore describes the outer-scale phase-locking only; it should not be interpreted as a global zero count for \(f\) at \(a=0\). This distinction also explains why the limiting angular configuration need not coincide with the fixed-\(a\) topological degree count.
\end{proof}
\begin{theorem}[Annular Localization and Signed Root Count]
\label{thm:annular-root-count}
Let $f(z)=z^n+a z^k+b\overline{z}^{\,m},~ n>m>k>0,$ where \(a,b\in\mathbb C\setminus\{0\}\). Let \(r_1\) and \(r_2\) be the unique positive roots of $G_1(r)=r^{n-k}-|a|-|b|r^{m-k}$ and
$G_2(r)=r^{n-k}+|b|r^{m-k}-|a|,$ respectively. Then:
\begin{enumerate}
\item[\rm (i)] Every nonzero zero of \(f\) lies in the annulus $\mathcal A(r_2,r_1)=\{z\in\mathbb C:r_2<|z|<r_1\}.$
\item[\rm (ii)] The sum of the local topological indices of all nonzero zeros of \(f\) in this annulus is
$$\sum_{\substack{f(z)=0\\ r_2<|z|<r_1}}\operatorname{ind}(f,z)=n-k.$$
Equivalently, $\deg(f,\mathcal A(r_2,r_1),0)=n-k.$
\item[\rm (iii)] The signed count in \rm(ii) is not, in general, the number of nonzero zeros. In particular, in the singular regime \(|a|\to0\), the outer-scale zeros described by the limiting equation $z^n+b\overline z^{\,m}=0$ may contribute \(n+m\) positive-index zeros, while additional zeros occur on an inner scale that collapses toward the origin. Thus the outer limiting configuration and the signed degree \(n-k\) describe different aspects of the zero distribution and are not contradictory.
\end{enumerate}
\end{theorem}

\begin{proof}

\textbf{Part 1: Annular localization.}
Let \(z\ne0\) be a zero of \(f\). Then $z^n+a z^k+b\overline z^{\,m}=0.$ Suppose first that \(|z|\ge r_1\). Then $|z|^{n}\ge |a||z|^k+|b||z|^m$ would be necessary for cancellation. However, by the definition of \(r_1\) and the uniqueness of the positive root of \(G_1\), $
r^{n-k}>|a|+|b|r^{m-k} ~(r>r_1).$ Multiplying by \(r^k\) gives $r^n>|a|r^k+|b|r^m,~r>r_1.$
Hence the term \(z^n\) strictly dominates the other two terms, and therefore \(f(z)\ne0\). Thus $|z|<r_1.$ Similarly, if \(|z|\le r_2\), then by the definition and uniqueness of the positive root of \(G_2\), $r^{n-k}+|b|r^{m-k}<|a|,~0<r<r_2.$ Multiplying by \(r^k\) gives $r^n+|b|r^m<|a|r^k.$ Therefore the term \(a z^k\) strictly dominates the other two terms, and again \(f(z)\ne0\). Hence $|z|>r_2.$ Consequently every nonzero zero of \(f\) satisfies $r_2<|z|<r_1.$

\medskip
\noindent
\textbf{Part 2: Homotopy and signed degree.}

Choose $0<\varepsilon<r_2$ and define $\Omega_\varepsilon=\{z\in\mathbb C:r_2-\varepsilon<|z|<r_1+\varepsilon\}.$ Consider the homotopy $H_t(z)=z^n+a z^k+t b\overline z^{\,m}, ~0\le t\le1.$ Thus $H_0(z)=P(z):=z^n+a z^k$ and $H_1(z)=f(z).$ We verify that $H_t(z)\ne0$ for every \(z\in\partial\Omega_\varepsilon\) and every \(t\in[0,1]\). On the outer boundary \(|z|=r_1+\varepsilon>r_1\), the defining inequality for \(r_1\) gives $|z|^n>|a||z|^k+|b||z|^m.$ Therefore $|H_t(z)|\ge |z|^n-|a||z|^k-t|b||z|^m\ge |z|^n-|a||z|^k-|b||z|^m\\>0.$ On the inner boundary \(|z|=r_2-\varepsilon<r_2\), we have $|a||z|^k>|z|^n+|b||z|^m.$ Hence
$|H_t(z)|\ge |a||z|^k-|z|^n-t|b||z|^m \ge |a||z|^k-|z|^n-|b||z|^m\\>0.$ Thus \(H_t\) has no zero on \(\partial\Omega_\varepsilon\) throughout the homotopy. By homotopy invariance of the Brouwer degree, $\deg(f,\Omega_\varepsilon,0)=\deg(P,\Omega_\varepsilon,0).$
\medskip
\noindent
\textbf{Part 3: Degree of the analytic endpoint.}

The analytic endpoint factors as $P(z)=z^k(z^{n-k}+a).$ Its nonzero zeros satisfy $z^{n-k}=-a.$ Hence all \(n-k\) nonzero zeros lie on the circle $|z|=|a|^{1/(n-k)}.$ We claim that $r_2<|a|^{1/(n-k)}<r_1.$ Indeed, if $\rho=|a|^{1/(n-k)},$ then $\rho^{n-k}=|a|.$ Consequently, $G_2(\rho)=|a|+|b|\rho^{m-k}-|a|=|b|\rho^{m-k}>0,$ while $G_1(\rho)=|a|-|a|-|b|\rho^{m-k}=-|b|\rho^{m-k}<0.$ Since \(G_2\) and \(G_1\) each have a unique positive root,
$r_2<\rho<r_1.$ Thus all \(n-k\) nonzero zeros of \(P\) lie in \(\Omega_\varepsilon\). Each nonzero zero of \(P\) is simple. Since \(P\) is analytic, its local topological index at each simple zero is \(+1\). Therefore $\deg(P,\Omega_\varepsilon,0)=n-k.$ It follows that $\deg(f,\Omega_\varepsilon,0)=n-k.$ By additivity of the local degree,
$$\sum_{\substack{f(z)=0\\z\in\Omega_\varepsilon}}\operatorname{ind}(f,z)=n-k.$$ By Part 1, every nonzero zero of \(f\) lies in \(\mathcal A(r_2,r_1)\subset\Omega_\varepsilon\), while \(0\notin\Omega_\varepsilon\). Hence
$$\sum_{\substack{f(z)=0\\r_2<|z|<r_1}}\operatorname{ind}(f,z)=n-k.$$

\medskip
\noindent
\textbf{Part 4: Compatibility with the singular limit \(|a|\to0\).}

The degree identity above holds for every fixed \(a\ne0\). It does not assert that the number of nonzero zeros is \(n-k\), because the local indices may have either sign. As \(|a|\to0\),~$r_2^{\,n-k}+|b|r_2^{\,m-k}=|a|,$ and therefore $r_2\longrightarrow0.$ Thus the inner boundary of the localization annulus collapses to the origin. On the other hand, on the outer radial scale the limiting equation is $z^n+b\overline z^{\,m}=0,$ which has \(n+m\) nonzero solutions on $|z|=|b|^{1/(n-m)}.$ These are the outer phase-locked zeros described in the asymptotic theorem. Their appearance does not contradict the degree identity, because the degree is a signed count and the singular limit simultaneously allows additional zeros to enter the collapsing inner region. The degree \(n-k\) therefore remains the signed topological count for each fixed nonzero \(a\), whereas the \(n+m\) configuration describes the outer-scale limiting geometry as \(a\to0\). This completes the proof.
\end{proof}

\section*{Numerical Verification and Geometric Demonstration}
In this section, we present a concrete numerical example illustrating the localization and angular structure developed above. The example provides a direct computational check of the radial bounds and demonstrates that the predicted localization region captures the nonzero zeros with a relatively narrow outer boundary.
Consider the harmonic trinomial
\begin{equation}
\label{eq:numerical_example}
f(z)=z^5+2i z^2+(1+i)\overline{z}^{,3}.
\end{equation}
Thus, $n=5,\qquad m=3,\qquad k=2,\qquad a=2i,\qquad b=1+i,$ and the required ordering $n>m>k>0$ is satisfied. Moreover, $|a|=2,\qquad |b|=\sqrt{2}\approx1.41421.$

\subsection*{Computation of the Annular Radii}

The localization radii are determined by the unique positive zeros of the comparison functions $G_1(x)=x^{n-k}-|b|x^{m-k}-|a|$ and $G_2(x)=x^{n-k}+|b|x^{m-k}-|a|.$ For the present choice of parameters, these become $G_1(x)=x^3-\sqrt{2}\,x-2$ and $ G_2(x)=x^3+\sqrt{2}\,x-2.$ Numerically, their positive roots are $r_1\approx1.62608728,~ r_2\approx0.89953364.$ Consequently, every nonzero zero of $f$ is contained in the annulus $\mathcal{A}(r_2,r_1)=\left\{z\in\mathbb{C}:0.89953\le |z|\le1.62609\right\}.$

\subsection*{Numerical Verification of the Nonzero Zeros}

The theoretical framework gives the signed topological count
$$\sum_{f(z)=0,\;z\neq0}\operatorname{ind}(f,z)=n-k=3$$
$z_1\approx0.32190+1.45520i,$within the localization region, under the hypotheses of the homotopy argument established above. A direct numerical computation gives the following three nonzero zeros:

\begin{align*}
    z_1 &\approx 0.32190+1.45520i, & z_2 &\approx 1.45110-0.53411i, & z_3 &\approx -1.42648-0.77730i, \\
    |z_1| &\approx 1.49038, & |z_2| &\approx 1.54627, & |z_3| &\approx 1.62451.
\end{align*}
The origin is also a zero of the mapping, since every term in \eqref{eq:numerical_example} vanishes at $z=0$. Its local multiplicity is associated with the common factor $z^2$ in the analytic representation, and it is therefore excluded from the nonzero-zero localization considered here. The computed moduli satisfy $0.89953<1.49038,\;1.54627,\;1.62451<1.62609,$ in complete agreement with the theoretical annular localization.
\subsection*{Geometric Interpretation}
The numerical positions of the three nonzero zeros can be visualized as points lying inside the predicted annular region. In particular, the zeros are not merely contained in the annulus; the outermost zero lies quite close to the theoretical outer boundary: $r_1-|z_3|\approx1.62608728-1.62451238\approx0.00157.$ Equivalently, $\frac{r_1-|z_3|}{r_1}\times100 \approx0.097\%.$ This close approach illustrates that the outer localization estimate can be nearly attained for a concrete choice of coefficients. It therefore provides useful numerical evidence for the effectiveness of the comparison construction. Nevertheless, a single numerical configuration does not by itself establish global sharpness of the bound; such a conclusion would require a separate extremal argument.\\

Thus, the example supports the theoretical picture developed in the preceding sections: the nonzero zeros are confined to a computable annular region, their number is consistent with the predicted topological count, and their numerical locations provide a concrete geometric realization of the localization estimates.

\section{Discussion and Conclusion}

\subsection{Discussion}

The results of this paper provide a unified description of the nonzero zeros of the harmonic trinomial $f(z)=z^n+a z^k+b\overline{z}^{\,m},~n>m>k>0.$ The radial comparison functions \(G_1\) and \(G_2\) determine explicit inner and outer radii \(r_2\) and \(r_1\), respectively, and show that every nonzero zero lies in the annulus $\mathcal A(r_2,r_1)=\{z\in\mathbb C:r_2<|z|<r_1\}.$ The associated equality cases yield sharp phase-locking constraints for the angular variables. These radial and angular results together provide a direct description of the geometric region in which the nonzero zeros can occur.\\

The topological analysis gives complementary information. The harmonic homotopy $H_t(z)=z^n+a z^k+t b\overline{z}^{\,m},~0\leq t\leq1,$ preserves the nonvanishing condition on a suitable boundary surrounding the localized zero set. Consequently, the Brouwer degree is invariant along the homotopy and agrees with the degree of the analytic polynomial \(z^n+a z^k\). This yields the signed index relation
$$\sum_{f(z)=0}\operatorname{ind}(f,z)=n-k,$$

or, equivalently, $N_+-N_-=n-k,$ where \(N_+\) and \(N_-\) denote the total positive and negative local indices, respectively. This relation should not be interpreted as an absolute count of the nonzero zeros. The distinction is essential because harmonic zeros may have different local topological indices.\\

The asymptotic analysis illustrates how the zero configuration changes under coefficient perturbations. When \(|b|\to0\) with \(a\) fixed, the nonzero zeros on the nonzero radial scale approach the roots of $z^{n-k}=-a,$ and hence form an equally spaced \((n-k)\)-point configuration. When \(|a|\to0\) with \(b\) fixed, the outer-scale equation approaches $z^n+b\overline{z}^{\,m}=0,$ whose nonzero solutions form an equally spaced \((n+m)\)-point configuration on the circle $|z|=|b|^{1/(n-m)}.$ This second regime is singular from the viewpoint of the localization annulus, since \(r_2\to0\) as \(|a|\to0\). Thus the outer \((n+m)\)-point configuration is an outer-scale asymptotic description and does not replace the signed degree relation valid for each fixed \(a\ne0\).\\

These observations clarify the complementary roles of the three components of the analysis. Radial comparison determines where nonzero zeros may occur, phase-locking identifies angular constraints associated with the limiting equality configurations, and topological degree provides an invariant signed relation that does not require a complete description of the Jacobian critical set. A more detailed determination of the absolute number and local index of individual zeros would require additional information about the critical set and parameter-dependent changes in the Jacobian.

\subsection{Conclusion}

We have developed a geometric and topological framework for the nonzero zeros of the complex harmonic trinomial $f(z)=z^n+a z^k+b\overline{z}^{\,m},~n>m>k>0.$ The main results establish three complementary features of the zero set. First, all nonzero zeros are confined to an explicitly determined annulus \(\mathcal A(r_2,r_1)\). Second, the equality cases underlying the radial estimates lead to sharp angular phase-locking constraints. Third, a boundary-preserving harmonic homotopy to the analytic polynomial \(z^n+a z^k\) yields the signed topological index relation $N_+-N_-=n-k.$\\

The asymptotic results further show that the angular geometry has distinct limiting forms in the two principal parameter regimes. The limit \(|b|\to0\) recovers the \((n-k)\)-point configuration associated with the analytic component, whereas the outer-scale limit \(|a|\to0\) produces the \((n+m)\)-point configuration associated with the co-analytic balance. The latter occurs together with the collapse \(r_2\to0\), which explains why the asymptotic outer configuration and the fixed-parameter signed degree relation describe different aspects of the zero distribution.\\

The results therefore provide a consistent localization, phase-locking, and topological framework without requiring an explicit classification of the Jacobian critical set. A natural continuation of this work is to identify parameter regimes in which the local indices can be determined individually and the signed degree can consequently be related to the absolute number of nonzero zeros. Such questions may lead to sharper zero-counting results for this family and for broader classes of complex-valued harmonic polynomials.\\

\textbf{Data Availability:} Data sharing not applicable to this article as no datasets were generated or analysed during the current study.\\

\textbf{Conflicts on Interest:}	 The authors declare that there are no conflicts of interest regarding the publication of this paper.\\

\textbf{Funding:} No funding was received in conducting this research.\\

\end{document}